\documentclass[11pt]{amsart}
\usepackage[T1]{fontenc}
\usepackage{lmodern,amsmath,amssymb,amsthm,mathtools,microtype}
\usepackage[margin=1in]{geometry}
\usepackage[colorlinks=true,linkcolor=blue,citecolor=blue,urlcolor=blue]{hyperref}
\numberwithin{equation}{section}
\newtheorem{theorem}{Theorem}[section]
\newtheorem{lemma}[theorem]{Lemma}
\newtheorem{proposition}[theorem]{Proposition}
\theoremstyle{remark}

\title[A local construction of nonuniqueness]{A local construction of nonuniqueness\ for the Hessian quotient on $S^3$}
\date{\today}

\author[F. Hong]{Fang Hong}
\address{Department of Mathematics and Statistics, McGill University, Montreal, Quebec, H3A 2K6, Canada.}
\email{\href{mailto:fang.hong@mail.mcgill.ca}{fang.hong@mail.mcgill.ca}}
\urladdr{\url{https://sites.google.com/view/fang-hong}}

\author[Z. Wang]{Zhizhang Wang}
\address{School of Mathematical Sciences, Fudan University, Shanghai 200433, China.}
\email{\href{mailto:zzwang@fudan.edu.cn}{zzwang@fudan.edu.cn}}

\author[S. Yin]{Shiqi Yin}
\address{School of Mathematical Sciences, Fudan University, Shanghai 200433, China.}
\email{\href{mailto:sqyin25@m.fudan.edu.cn}{sqyin25@m.fudan.edu.cn}}

\begin{document}
\begin{abstract}
We construct two smooth strictly convex support functions on $S^3$ with
the same Hessian quotient $\sigma_3/\sigma_2$, whose corresponding
hypersurfaces in $\mathbb R^4$ are not translates of one another. 
\end{abstract}
\maketitle

\section{Introduction}

A basic problem in convex geometry is to determine a closed strictly
convex hypersurface from curvature data prescribed as functions of its
outer unit normal. Strict convexity makes the Gauss map a diffeomorphism,
so that the data can be viewed as functions on the unit sphere. The
classical Minkowski problem prescribes the Gauss curvature and has a
uniqueness theory up to translation; see Schneider \cite{Schneider}
for the convex-geometric theory and Cheng--Yau \cite{ChengYau} for
regularity of its solutions. For hypersurfaces of dimension $n\geqslant3$, Alexandrov
\cite[Part~I, p.~351]{Alexandrov} and Chern
\cite[p.~948]{Chern1959} explicitly asked whether the mean curvature,
prescribed as a function of the outer normal, determines a closed
strictly convex hypersurface up to translation.
More generally, they posed the same question for the $k$th elementary
symmetric function of the principal curvatures, $1\leqslant k<n$;
see also \cite[p.~449]{Chern1960}.
Prescribing Weingarten curvatures through the inverse Gauss map was
studied systematically by Guan and Guan \cite{GuanGuan}.

In this paper, we consider whether a smooth closed strictly convex
hypersurface in $\mathbb R^4$ is determined, up to translation, by its
mean curvature as a function of the outer unit normal. Throughout,
mean curvature denotes the sum of the principal curvatures.
Let $u$ be the support function of such a hypersurface enclosing the
origin. Its inverse Gauss map is
\begin{equation}\label{eq:inversegauss}
 X_u(x)=u(x)x+\nabla u(x),\qquad x\in S^3,
\end{equation}
where $g$ and $\nabla$ are the round metric and connection on $S^3$.
We use the notation
\begin{equation}\label{eq:operators}
 W(u)=\nabla^2u+ug,\qquad
 H(u)=\operatorname{tr}\bigl(W(u)^{-1}\bigr),\qquad
 Q(u)=\frac{\sigma_3(W(u))}{\sigma_2(W(u))}=\frac1{H(u)},
\end{equation}
where $W(u)>0$ and $\sigma_k$ is the $k$th elementary symmetric
polynomial of the eigenvalues. Identifying both tangent spaces with
$x^\perp$, we obtain $dX_u=W(u)$ by differentiating
\eqref{eq:inversegauss}. Thus the eigenvalues of $W(u)$ are the principal radii
of curvature, and $H(u)(x)$ is the mean curvature at the point with
outer normal $x$. Prescribing this curvature to be $1/f(x)$, for a
given smooth $f>0$, is therefore equivalent to
\begin{equation}\label{eq:prescribed}
 \frac{\sigma_3(\nabla^2u+ug)}{\sigma_2(\nabla^2u+ug)}=f
 \quad\text{on }S^3,\qquad \nabla^2u+ug>0.
\end{equation}
Translation adds the restriction of a linear function to $u$ and
leaves $W(u)$ unchanged. Thus the natural question is whether solutions of \eqref{eq:prescribed} are unique up to translation.
The related Christoffel--Minkowski problem prescribes elementary
symmetric functions of the principal radii, rather than of the
principal curvatures. Alexandrov \cite[\S7, Theorem~I]{Alexandrov1937}
proved uniqueness up to translation for smooth closed strictly convex
hypersurfaces in $\mathbb R^{n+1}$ when $\sigma_k$ of the principal radii,
for any fixed $1\leqslant k\leqslant n$, is prescribed as a function of the outer
normal; see also Chern \cite[Theorem~2]{Chern1959} for the smooth
formulation.
For convex bodies with nonempty interior, the surface area measure determines the body up to translation \cite[\S3, pp.~36--37]{Alexandrov1938}. Fenchel and Jessen \cite[\S6, XI, p.~26]{FenchelJessen} proved this for each area measure of order $1\leqslant k\leqslant n$.
For existence results and further background, see
\cite{GuanMa,Schneider}.

In $\mathbb R^3$, Alexandrov \cite[p.~102]{Alexandrov1939} proved that two closed analytic strictly convex surfaces with the same mean curvature at points with the same outer normal are translates. Pogorelov \cite{Pogorelov1948} proved uniqueness for $C^4$ surfaces with $C^3$ data. Hartman and Wintner \cite[Appendix, pp.~330--331]{HartmanWintner} reduced these assumptions to $C^3$ for the surfaces and $C^2$ for the data. Alexandrov \cite[Theorem~9, p.~350]{Alexandrov} announced uniqueness for $C^2$ surfaces. Guan, Wang and Zhang \cite{GuanWangZhang} gave a new proof and established extensions under weaker regularity assumptions. G\'alvez and Mira \cite{GalvezMira2016} proved that, if a strictly convex sphere realizes a prescribed mean curvature function on $S^2$, every immersed sphere realizing the same function is its translate. Their subsequent work \cite{GalvezMira2020} treated general elliptic curvature relations and resolved Alexandrov's corresponding uniqueness conjecture for immersed spheres in $\mathbb R^3$.

If $\kappa_1+\kappa_2=2c$ for a constant $c>0$, then $(\kappa_1-c)(\kappa_2-c)\leqslant0$. Alexandrov \cite[Theorem~1a]{Alexandrov1966} proved that this inequality alone forces a closed analytic strictly convex surface in $\mathbb R^3$ to be a sphere of radius $1/c$. Panina \cite[pp.~301--302]{Panina} pointed out an error in Pogorelov's argument \cite{Pogorelov1998,Pogorelov1999} for the $C^2$ case. Martinez-Maure \cite{MartinezMaure} and Panina \cite[Theorem~6.1]{Panina} gave $C^2$ and $C^\infty$ counterexamples, respectively. For a surface with support function $u$, the inequality reads $\det W(w)\leqslant0$ on $S^2$, where $w=u-1/c$. These examples show that this condition alone does not force $w$ to be linear \cite[Remark~8]{GuanWangZhang}. As G\'alvez and Mira \cite[pp.~2451--2452]{GalvezMira2026} explain, the $1$-homogeneous extension of $w$ in Martinez-Maure's example solves a nonuniformly elliptic equation.

To see where the dimension enters, let $u_1$ and $u_2$ be the support functions of two closed strictly convex $C^2$ surfaces in $\mathbb R^3$ with the same mean curvature data. For the reduction to a linear elliptic equation for $u_1-u_2$, see Alexandrov \cite[Theorem~2, p.~359]{Alexandrov1957} and Pogorelov \cite[Ch.~VII, \S4]{Pogorelov1973}. The extension $v$ of $u_1 - u_2$ by homogeneity of degree one belongs to $W^{2,2}_{\mathrm{loc}}(\mathbb R^3)$ and satisfies a uniformly elliptic equation $a^{ij}D_{ij}v = 0$ \cite[pp.~330--331]{GuanWangZhang}. Han, Nadirashvili and Yuan \cite[Theorem~1.1]{HanNadirashviliYuan} proved that every such solution is linear, which gives uniqueness up to translation. They also showed that for suitable coefficients in $\mathbb R^4$ the equation admits a nonlinear solution homogeneous of degree one. For prescribed mean curvature, however, the tangential coefficient matrix is constrained to be the average of $W((1 - s)u_1 + s u_2)^{-2}$ over $0 \leqslant s \leqslant 1$.

In higher dimensions, Guan and Guan \cite{GuanGuan} studied the
prescription of the $k$th Weingarten curvature for $1\leqslant k<n$ on
closed strictly convex hypersurfaces in $\mathbb R^{n+1}$. Their
Theorem~1.1 and Corollary~1.2 give existence for positive data invariant
under a group of spherical isometries with no common fixed point,
in particular for positive even data. Here evenness means invariance
under the antipodal map, $\psi(-x)=\psi(x)$. They also proved that, when
the prescribed curvature is sufficiently close to a positive constant
in $C^{1,1}$, any solution is unique up to translation
\cite[Theorem~1.4]{GuanGuan}. The general uniqueness problem beyond
this regime was explicitly left open in \cite[p.~657]{GuanGuan}.

Recent developments include the $L_p$ prescriptions
$u^{p-1}\sigma_k(\kappa)=\psi$, where $\kappa$ denotes the principal
curvatures. Hu and Ivaki \cite{HuIvaki} proved existence of
origin-symmetric strictly convex solutions for positive even data in
the range $1<p<k+1$, $1\leqslant k<n$. Mei, Wang and Weng \cite{MeiWangWeng} studied
$L_p$ quotient curvature prescriptions and related eigenvalue problems
for $p>1$. For the Hessian quotient operators themselves, Guan and
Sroka \cite{GuanSroka} established a special concavity property and
a Jacobi inequality. Uniqueness up to translation for the unweighted
prescription, corresponding to $p=1$, remains a separate question.
Our main result gives a negative answer, in $\mathbb R^4$, to the
higher-dimensional mean-curvature uniqueness question posed by
Alexandrov and Chern.

	On $S^2$, the linearized equation $\operatorname{tr}(W(U)^{-2}W(\phi))=0$ at a strictly convex function $U$ reads $a_1\lambda_1+a_2\lambda_2=0$ in an eigenframe of $W(\phi)$, where $a_i=(W(U)^{-2})_{ii}$. 
	Uniform	ellipticity thus gives $|\lambda_1|\approx C|\lambda_2|$, the key estimate
	in the maximum principle proof of linearity	\cite[Lemmas~4--5]{GuanWangZhang}. 
	On $S^3$, such argument breaks down, which motivates the following counterexample.

\begin{theorem}\label{thm:main}
There exist $f,u_+,u_-\in C^\infty(S^3)$ such that
\[
 f>0,\qquad u_\pm>0,\qquad W(u_\pm)>0,\qquad
 Q(u_+)=Q(u_-)=f,
\]
and $u_+-u_-$ is not the restriction of a linear function on
$\mathbb R^4$.
Consequently, there exist two smooth closed strictly convex
hypersurfaces in $\mathbb R^4$ which are not translates and have
the same mean curvature at points with the same outer unit normal.
\end{theorem}

	The three functions $f,u_{+},u_{-}$ in Theorem~\ref{thm:main} can be chosen invariant under
	$O(2)\times O(2)$ acting on $\mathbb R^2\oplus\mathbb R^2$, where the group action is defined in \eqref{eq:defn.G.act}.
Since $O(2)\times O(2)$ contains the antipodal map, the prescribed
function and both support functions in Theorem~\ref{thm:main} are even.
Thus uniqueness fails even within a class of origin-symmetric
strictly convex hypersurfaces for which existence is ensured by
\cite{GuanGuan}. The pairs arise from a local construction around a
suitable strictly convex background, and their common prescribed
function may vary along the family.


The paper is organized as follows. Section~2 introduces the invariant
setting and the conditional construction theorem.
Section~\ref{sec:proofs} proves the main results.
	Appendix~\ref{app:radii} gives the principal-radius formulas 
	Appendix~\ref{app:linear} develops properties of some operators used;
and Appendix~\ref{app:existence} constructs $U,\phi,\eta$.

\textbf{Disclosure on AI Assistance.}
 Artificial intelligence tools (Openai's ChatGPT) were used extensively in this work for exploratory derivations, drafting, and exposition. 
The key observation that the constructed function can be chosen as $G$-invariant enables a substantial simplification of the proof and was made by the authors. 
All proofs and results have been independently verified by the authors, who take full responsibility for the content of the manuscript.

\section{Preliminaries}

We retain the notation $W$, $H$, and $Q$ from \eqref{eq:operators}.

For $x\in S^3 \subset \mathbb R^4$, we write
$$
 x=(\cos t\,\xi,\sin t\,\zeta),\qquad
 0\leqslant t\leqslant\frac\pi2,\quad \xi,\zeta\in S^1.
$$
In the coordinate $(t,\xi,\zeta)$, the metric on $S^3$ can be written as
$$g=dt^2+\cos^2t\,g_{S^1}(\xi)+\sin^2t\,g_{S^1}(\zeta).$$

For $G \coloneqq O(2)\times O(2)$, there is a natural action of $G$ on $S^3$. For any  $g = (g_1, g_2)\in G$, and any $ x=(\cos t\,\xi,\sin t\,\zeta) $, the group action is given by
\begin{align}\label{eq:defn.G.act}
	g\cdot x =  (\cos t\, g_1\cdot\xi,\sin t\,g_2\cdot\zeta).
\end{align}
Every function used in the construction is $G$-invariant and hence
depends only on $t$. We identify such a function with its profile on
$[0,\pi/2]$. A smooth profile defines a smooth function on $S^3$
precisely when it has smooth even extensions at both endpoints;
see Appendix~\ref{app:radii} for this endpoint criterion.
The notation $C^{k,\alpha}(S^3)^G$ denotes the closed subspace of
$G$-invariant functions, with the H\"older norm on $S^3$.

For a $G$-invariant function $v$, set
\begin{equation}\label{eq:radii}
 r_0(v)=v''+v,\qquad
 r_+(v)=v+\cot t\,v',\qquad
 r_-(v)=v-\tan t\,v'.
\end{equation}
These are the eigenvalues of $W(v)$ in the meridian direction,
the $\zeta$-circle direction, and the $\xi$-circle direction,
respectively; see Appendix~\ref{app:radii} for the calculation and
the endpoint values. In particular, for a $G$-invariant $v$ with $W(v)>0$,
\begin{equation}\label{eq:trace}
 H(v)=\sum_{i\in\{0,+,-\}}\frac1{r_i(v)}.
\end{equation}

For $U,h \in C^2(S^3)^G$ with $W(U)>0$, we define
\begin{equation}\label{eq:J}
 J_Uh=\operatorname{tr}\bigl(W(U)^{-2}W(h)\bigr)
     =\sum_{i\in\{0,+,-\}}\frac{r_i(h)}{r_i(U)^2}.
\end{equation}
The second equality is used only for $G$-invariant $U,h$.
Differentiation of \eqref{eq:operators} gives
\begin{align}\label{eq:linearization}
 DH(U)[h]=
 \left.\frac{d}{d\ell} H(U+\ell h)\right|_{\ell=0}=
 &-J_Uh,
 \\
  L_Uh=
  DQ(U)[h]= 
  \left.\frac{d}{d\ell} Q(U+\ell h)\right|_{\ell=0}=
  &Q(U)^2J_Uh.
\end{align}
In particular, $L_U$ and $J_U$ have the same kernel.

%

Expanding the definition of $J_U$ from \eqref{eq:J}, we obtain
\[
J_Uh
=\frac{h''}{r_0(U)^2}
+\left(\frac{\cot t}{r_+(U)^2}
-\frac{\tan t}{r_-(U)^2}\right)h'
+\left(\frac1{r_0(U)^2}
+\frac1{r_+(U)^2}
+\frac1{r_-(U)^2}\right)h.
\]
To put this operator in divergence form, we seek positive functions
$M_U$ and $P_U$ such that 
\begin{align}\label{eq:tmp.MU.PU}
\begin{aligned}
 M_U\left[
 \frac{h''}{r_0(U)^2}
 +\left(\frac{\cot t}{r_+(U)^2}
       -\frac{\tan t}{r_-(U)^2}\right)h'
 \right]
 &=(P_Uh')'\\
 &=P_Uh''+P_U'h'.
\end{aligned}
\end{align}
Comparing the coefficients in \eqref{eq:tmp.MU.PU} of $h''$ and $h'$ gives
\[
P_U=\frac{M_U}{r_0(U)^2},
\qquad
P_U'=M_U\left(
\frac{\cot t}{r_+(U)^2}
-\frac{\tan t}{r_-(U)^2}\right).
\]
Consequently, $M_U=P_Ur_0(U)^2$, and the second identity becomes
\[
\frac{P_U'}{P_U}
=\frac{r_0(U)^2}{r_+(U)^2}\cot t
-\frac{r_0(U)^2}{r_-(U)^2}\tan t.
\]
Solving this first-order equation with the initial condition
$P_U(\pi/4)=1$, we define
\begin{equation}\label{eq:P}
	P_U(t)=\exp\left(
	\int_{\pi/4}^{t}
	\left\{
	\frac{r_0(U)(s)^2}{r_+(U)(s)^2}\cot s
	-\frac{r_0(U)(s)^2}{r_-(U)(s)^2}\tan s
	\right\}\,ds\right).
\end{equation}
Setting $M_U=P_Ur_0(U)^2$ now gives
\[
M_UJ_Uh
=(P_Uh')'
+P_U\left(
1+\frac{r_0(U)^2}{r_+(U)^2}
+\frac{r_0(U)^2}{r_-(U)^2}\right)h.
\]

This identity naturally determines the weighted inner product
\begin{equation}\label{eq:inner}
	M_U(t)=P_U(t)r_0(U)(t)^2,
	\qquad
	\langle v,w\rangle_U
	=\int_0^{\pi/2}M_Uvw\,dt.
\end{equation}
Indeed, integration by parts yields
\[
\langle v,J_Uw\rangle_U-\langle J_Uv,w\rangle_U
=\bigl[P_U(vw'-v'w)\bigr]_{0}^{\pi/2}=0.
\]
The boundary term vanishes for smooth invariant profiles because
$P_U$ vanishes linearly at both endpoints, as verified in
Appendix~\ref{app:linear}. Thus $J_U$ is symmetric with respect
to this weighted inner product.

We use the following conditional theorem to establish our main result.

\begin{theorem}[Conditional construction]\label{thm:conditional}
Fix $0<\alpha<1$. Suppose that
$U,\phi,\eta\in C^\infty(S^3)^G$ satisfy
\begin{align}
 &U>0,\qquad r_0(U)>0,\quad r_+(U)>0,\quad r_-(U)>0,
 \label{eq:positive}\\
 &J_U\phi=0,\qquad \langle\phi,\phi\rangle_U=1,
 \label{eq:kernel}\\
 &\int_0^{\pi/2}M_U\phi
   \sum_{i\in\{0,+,-\}}
   \frac{r_i(\eta)r_i(\phi)}{r_i(U)^3}\,dt\neq0.
 \label{eq:transverse}
\end{align}
There exist $\varepsilon>0$ and real analytic maps
\[
 s:(-\varepsilon,\varepsilon)\longrightarrow\mathbb R,
 \qquad
 w:(-\varepsilon,\varepsilon)\longrightarrow C^{2,\alpha}(S^3)^G
\]
such that for every $|z|<\varepsilon$,
\begin{gather}
 s(0)=0,\qquad w(0)=0,\qquad
 \langle w(z),\phi\rangle_U=0,\label{eq:normalization}\\
 s(-z)=s(z),\qquad w(-z)=w(z),\qquad
 |s(z)|+\|w(z)\|_{C^{2,\alpha}}\leqslant C z^2.
 \label{eq:orders}
\end{gather}
For every $0<|z|<\varepsilon$, the functions
\begin{equation}\label{eq:pair}
 u_\pm=U+s(z)\eta\pm z\bigl(\phi+w(z)\bigr)
\end{equation}
are smooth and satisfy
\begin{equation}\label{eq:conclusion}
 u_\pm>0,\qquad W(u_\pm)>0,\qquad Q(u_+)=Q(u_-).
\end{equation}
Moreover, $u_+-u_-$ is not the restriction on $S^3$ of a linear function on
$\mathbb R^4$. 
Consequently, their corresponding strictly convex hypersurfaces
are not translates of one another.
\end{theorem}

Proposition~\ref{prop:allhypotheses} in Appendix~\ref{app:existence}
verifies the three conditions \eqref{eq:positive}--\eqref{eq:transverse}.
Thus this conditional theorem implies Theorem~\ref{thm:main}.
No explicit formula for $U$, $\phi$, or $\eta$ is needed in the
proof of the conditional theorem.
The condition \eqref{eq:transverse} is essential to the particular
implicit-function argument below.

\section{Proofs of the main results}\label{sec:proofs}
To establish $Q(u_+) = Q(u_-)$, we define the following quantity $\mathcal F(s,w,z)$.
For $s,z\in\mathbb R$ and $w\in C^{2,\alpha}(S^3)^G$ near zero,
with $\langle w,\phi\rangle_U=0$, define
\begin{equation}\label{eq:F}
 \mathcal F(s,w,z)=
 \sum_{i\in\{0,+,-\}}
 \frac{r_i(\phi+w)}
 {r_i(U+s\eta)^2-z^2r_i(\phi+w)^2}.
\end{equation}
By \eqref{eq:positive}, a neighborhood of $(0,0,0)$ can be chosen
so that
\begin{equation}\label{eq:denominators}
 r_i(U+s\eta)\pm z r_i(\phi+w)>0
 \qquad(i=0,+,-).
\end{equation}
On this neighborhood, $\mathcal F$ is a real analytic map into
$C^{0,\alpha}(S^3)^G$. Its intrinsic expression is
\begin{equation}\label{eq:integralF}
 \mathcal F(s,w,z)=\frac12\int_{-1}^{1}
 J_{\,U+s\eta+\theta z(\phi+w)}(\phi+w)\,d\theta.
\end{equation}
Formula \eqref{eq:integralF} shows that \eqref{eq:F} is well defined
on $S^3$ and extends $\mathcal F$ to arbitrary nearby
$w\in C^{2,\alpha}(S^3)$. The map $v\mapsto W(v)$ is bounded
linear, and matrix inversion is real analytic on the open set of
invertible $C^{0,\alpha}$ matrix fields. Hence \eqref{eq:integralF}
defines a real analytic map $\mathcal F$.

Note that at $z=0$, we have:
\begin{equation}\label{eq:Fatzero}
	\mathcal F(s,w,0)=J_{U+s\eta}(\phi+w),\qquad
	\mathcal F(0,0,0)=J_U\phi=0.
\end{equation}
Also,
\begin{equation}\label{eq:Feven}
	\mathcal F(s,w,-z)=\mathcal F(s,w,z).
\end{equation}

For $G$-invariant functions, linearity of $r_i$ and the identity
\[
 \frac1{a+zb}-\frac1{a-zb}
 =-\frac{2zb}{a^2-z^2b^2}
\]
give the exact equality
\begin{equation}\label{eq:exact}
 \begin{split}
 &H\bigl(U+s\eta+z(\phi+w)\bigr)
  -H\bigl(U+s\eta-z(\phi+w)\bigr)\\
 &\hspace{35mm}=-2z\,\mathcal F(s,w,z).
 \end{split}
\end{equation}
For $z\neq0$, solving $\mathcal F(s,w,z)=0$ therefore gives equality
of $H$, and hence equality of $Q$.

\begin{lemma}\label{lem:inverse}
Under \eqref{eq:positive}--\eqref{eq:transverse}, the derivative
\begin{equation}\label{eq:derivative}
 \begin{split}
 D_{(s,w)}\mathcal F(0,0,0)[a,h]
 =
 \left.\frac{d}{d\ell} \mathcal F(\ell a,\ell h,0)\right|_{\ell=0}
 &=J_Uh-2a\sum_{i\in\{0,+,-\}}
       \frac{r_i(\eta)r_i(\phi)}{r_i(U)^3}
 \end{split}
\end{equation}
is a bounded isomorphism from
\[
 \mathbb R\times
 \{h\in C^{2,\alpha}(S^3)^G:\langle h,\phi\rangle_U=0\}
 \quad\text{onto}\quad C^{0,\alpha}(S^3)^G.
\]
\end{lemma}

\begin{proof}
Differentiating \eqref{eq:F} gives \eqref{eq:derivative}.
Appendix~\ref{app:linear} proves that
\begin{equation}\label{eq:range}
 \begin{split}
 J_U:\{h\in C^{2,\alpha}(S^3)^G:
          \langle h,\phi\rangle_U=0\}
 \longrightarrow
 \{f\in C^{0,\alpha}(S^3)^G:
          \langle f,\phi\rangle_U=0\}
 \end{split}
\end{equation}
is a bounded isomorphism. In particular,
$\langle J_Uh,\phi\rangle_U=0$.

Given $f\in C^{0,\alpha}(S^3)^G$, taking the inner product of
\eqref{eq:derivative} with $\phi$ forces
\begin{equation}\label{eq:a}
 a=-\frac{\langle f,\phi\rangle_U}
 {\displaystyle 2\int_0^{\pi/2}M_U\phi
       \sum_{i\in\{0,+,-\}}
       \frac{r_i(\eta)r_i(\phi)}{r_i(U)^3}\,dt}.
\end{equation}
The denominator is nonzero by \eqref{eq:transverse}. For this
unique $a$, the function
\[
 f+2a\sum_{i\in\{0,+,-\}}
       \frac{r_i(\eta)r_i(\phi)}{r_i(U)^3}
\]
is orthogonal to $\phi$. Equation \eqref{eq:range} therefore gives
a unique $h\perp_U\phi$ whose image under \eqref{eq:derivative}
is $f$. The formula for $a$ and the bound for the inverse in
\eqref{eq:range} give
\[
 |a|+\|h\|_{C^{2,\alpha}}\leqslant C\|f\|_{C^{0,\alpha}}.
\]
\end{proof}

\begin{proof}[Proof of Theorem~\ref{thm:conditional}]
Apply the real analytic implicit function theorem in Banach spaces
\cite[Theorem~4.5.4]{BuffoniToland} to $\mathcal F$,
treating $(s,w)$ as the unknown and $z$ as the parameter.
Equations \eqref{eq:Fatzero} and Lemma~\ref{lem:inverse} give
unique real analytic functions $s(z),w(z)$ near zero such that
\begin{equation}\label{eq:IFT}
 \mathcal F(s(z),w(z),z)=0,\qquad
 s(0)=0,\quad w(0)=0,\quad
 \langle w(z),\phi\rangle_U=0.
\end{equation}
By \eqref{eq:Feven}, both $(s(z),w(z))$ and $(s(-z),w(-z))$
solve the same equation at parameter $z$. Local uniqueness implies
\[
 s(-z)=s(z),\qquad w(-z)=w(z).
\]
Thus $s'(0)=0$ and $w'(0)=0$. Taylor's theorem in
$\mathbb R\times C^{2,\alpha}(S^3)^G$ proves \eqref{eq:orders}.

We define $u_\pm$ by \eqref{eq:pair}. The preceding construction gives
\begin{equation}\label{eq:expansion}
 u_\pm=U\pm z\phi+O(z^2)
 \quad\text{in }C^{2,\alpha}(S^3).
\end{equation}
Since $U>0$ and $W(U)>0$ on the compact sphere, these inequalities
persist for $u_\pm$ when $|z|$ is sufficiently small.
Equations \eqref{eq:exact} and \eqref{eq:IFT} give
\[
 H(u_+)=H(u_-),\qquad Q(u_+)=Q(u_-).
\]

We next verify smoothness. Fix $z\neq0$ sufficiently small, and
regard $s=s(z)$ and $z$ as fixed. Differentiation of
\eqref{eq:exact} with respect to $w$ gives
\begin{equation}\label{eq:elliptic}
 \begin{aligned}
 D_w\mathcal F(s,w,z)[h]
 &=\left.\frac{d}{d\ell}\mathcal F(s,w+\ell h,z)\right|_{\ell=0}\\
 &=\frac12\bigl(J_{u_+}h+J_{u_-}h\bigr)\\
 &=\frac12\operatorname{tr}
 \left[\bigl(W(u_+)^{-2}+W(u_-)^{-2}\bigr)W(h)\right].
 \end{aligned}
\end{equation}
The principal coefficient tensor is uniformly positive definite.
The equation is smooth in its arguments on the region
$W(u_\pm)>0$, and $w$ is already $C^{2,\alpha}$.
Local difference quotients and Schauder estimates therefore give
$w\in C^{3,\alpha}$; differentiating the equation and repeating
gives $w\in C^{k,\alpha}$ for every $k$. This argument is carried
out in sphere charts using \eqref{eq:integralF}, so it also applies
at the two singular orbits. Hence $w(z)$ and $u_\pm$ are smooth.

The normalization gives
\begin{equation}\label{eq:distinct}
 \langle u_+-u_-,\phi\rangle_U
 =2z\langle\phi+w(z),\phi\rangle_U=2z\neq0.
\end{equation}
Every $G$-invariant restriction of a linear function on
$\mathbb R^2\oplus\mathbb R^2$ is zero. Indeed, writing it as
$\langle a_1,p\rangle+\langle a_2,q\rangle$, invariance under
$(-I,I)$ gives $a_1=0$, and invariance under $(I,-I)$ gives
$a_2=0$. Since $u_+-u_-$ is $G$-invariant and nonzero by
\eqref{eq:distinct}, it cannot be linear.

\end{proof}

\begin{proof}[Proof of Theorem~\ref{thm:main}]
Proposition~\ref{prop:allhypotheses} supplies smooth invariant
$U,\phi,\eta$ satisfying \eqref{eq:positive}--\eqref{eq:transverse}.
Apply Theorem~\ref{thm:conditional}, fix any sufficiently small
$z\neq0$, and set
\[
 f=Q(u_+)=Q(u_-).
\]
The functions $u_\pm$ are smooth and positive with $W(u_\pm)>0$,
so $f$ is smooth and positive. They are $G$-invariant, and hence
so is $f$. Their difference is not linear by
Theorem~\ref{thm:conditional}. The inverse Gauss maps
\eqref{eq:inversegauss} therefore give two smooth closed strictly
convex hypersurfaces which are not translates and whose mean
curvatures, as functions of the outer normal, both equal $1/f$.
\end{proof}


\appendix

\section{The eigenvalues of \texorpdfstring{$W(v)$}{W(v)} for invariant functions}
\label{app:radii}

We compute the eigenvalues of
\[
W(v)=\nabla^2v+vg
\]
when $v$ is invariant under $G=O(2)\times O(2)$.
Write
\[
x=(\cos t\,\xi,\sin t\,\zeta),\qquad
\xi=(\cos\theta,\sin\theta),\qquad
\zeta=(\cos\varphi,\sin\varphi).
\]
On $0<t<\pi/2$, the coordinate vector fields are mutually
orthogonal and have squared lengths
\[
|\partial_t|^2=1,\qquad
|\partial_\theta|^2=\cos^2t,\qquad
|\partial_\varphi|^2=\sin^2t.
\]
Thus the round metric and its inverse have matrices
\[
(g_{ij})=
\begin{pmatrix}
	1&0&0\\
	0&\cos^2t&0\\
	0&0&\sin^2t
\end{pmatrix},
\qquad
(g^{ij})=
\begin{pmatrix}
	1&0&0\\
	0&\cos^{-2}t&0\\
	0&0&\sin^{-2}t
\end{pmatrix}.
\]

The Christoffel symbols are given by
\[
\Gamma^k_{ij}
=\frac12g^{k\ell}
\left(
\partial_i g_{j\ell}
+\partial_j g_{i\ell}
-\partial_\ell g_{ij}
\right).
\]
Since the metric coefficients depend only on $t$, the only
nonzero Christoffel symbols are
\begin{align*}
	\Gamma^t_{\theta\theta}
	&=-\frac12\partial_t(\cos^2t)
	=\sin t\cos t,\\
	\Gamma^t_{\varphi\varphi}
	&=-\frac12\partial_t(\sin^2t)
	=-\sin t\cos t,\\
	\Gamma^\theta_{t\theta}
	=\Gamma^\theta_{\theta t}
	&=\frac{1}{2\cos^2t}\partial_t(\cos^2t)
	=-\tan t,\\
	\Gamma^\varphi_{t\varphi}
	=\Gamma^\varphi_{\varphi t}
	&=\frac{1}{2\sin^2t}\partial_t(\sin^2t)
	=\cot t.
\end{align*}

For a $G$-invariant function $v=v(t)$, we have
$\partial_\theta v=\partial_\varphi v=0$. Hence
\[
(\nabla^2v)_{ij}
=\partial_i\partial_jv-\Gamma^k_{ij}\partial_kv
=\partial_i\partial_jv-\Gamma^t_{ij}v'.
\]
It follows that
\begin{align*}
	(\nabla^2v)_{tt}&=v'',\\
	(\nabla^2v)_{\theta\theta}
	&=-\sin t\cos t\,v',\\
	(\nabla^2v)_{\varphi\varphi}
	&=\sin t\cos t\,v',
\end{align*}
and all mixed components vanish.

To obtain the eigenvalues, we regard $W(v)$ as an endomorphism
by raising its first index:
\[
W(v)^i{}_j
=g^{ik}\bigl((\nabla^2v)_{kj}+vg_{kj}\bigr).
\]
In the coordinate basis
$(\partial_t,\partial_\theta,\partial_\varphi)$, its matrix is
\[
\bigl(W(v)^i{}_j\bigr)
=
\begin{pmatrix}
	v''+v&0&0\\
	0&v-\tan t\,v'&0\\
	0&0&v+\cot t\,v'
\end{pmatrix}.
\]
Equivalently, in the orthonormal directions
\[
\partial_t,\qquad
\frac1{\sin t}\partial_\varphi,\qquad
\frac1{\cos t}\partial_\theta,
\]
the eigenvalues are, respectively,
\[
r_0(v)=v''+v,\qquad
r_+(v)=v+\cot t\,v',\qquad
r_-(v)=v-\tan t\,v'.
\]
These are the meridian direction, the $\zeta$-circle direction,
and the $\xi$-circle direction.

In particular,
\[
W(v)>0
\quad\Longleftrightarrow\quad
r_0(v)>0,\quad r_+(v)>0,\quad r_-(v)>0.
\]
Under this positivity assumption, the inverse endomorphism
has eigenvalues $r_0(v)^{-1}$, $r_+(v)^{-1}$, and
$r_-(v)^{-1}$. Therefore
\[
H(v)=\operatorname{tr}\bigl(W(v)^{-1}\bigr)
=\frac1{r_0(v)}+\frac1{r_+(v)}+\frac1{r_-(v)}.
\]

Although these coordinates degenerate at $t=0$ and $t=\pi/2$,
the radius formulas extend smoothly to both endpoints.
Indeed, smoothness and $G$-invariance imply
\[
v(-t)=v(t),\qquad
v\left(\frac\pi2+s\right)
=v\left(\frac\pi2-s\right)
\]
for the corresponding local extensions of the profile.
The first identity follows by replacing $\zeta$ with $-\zeta$,
and the second by replacing $\xi$ with $-\xi$.
Consequently,
\[
v^{(2j+1)}(0)=v^{(2j+1)}(\pi/2)=0
\qquad(j\geqslant0).
\]
In particular,
\[
v'(t)=v''(0)t+O(t^3)
\quad\text{as }t\to0,
\]
and
\[
v'\left(\frac\pi2-s\right)
=-v''\left(\frac\pi2\right)s+O(s^3)
\quad\text{as }s\to0.
\]
Thus the endpoint values are
\begin{align*}
	r_0(v)(0)=r_+(v)(0)&=v''(0)+v(0),
	&
	r_-(v)(0)&=v(0),\\
	r_0(v)(\pi/2)=r_-(v)(\pi/2)
	&=v''(\pi/2)+v(\pi/2),
	&
	r_+(v)(\pi/2)&=v(\pi/2).
\end{align*}
More generally, the smooth even extensions of $v$ show that
$\cot t\,v'$ and $\tan t\,v'$ have smooth even extensions
at both endpoints. Hence all three radius functions are
well-defined there, and the eigenvalue and trace identities
extend to the endpoints by continuity.

Conversely, any smooth function of $t\in[0,\pi/2]$ with smooth even
extensions at both endpoints induces a smooth $G$-invariant function
on $S^3$.

\section{The weighted operator and its inverse}\label{app:linear}

This appendix proves the linear facts used in
Lemma~\ref{lem:inverse}. No assumption about \eqref{eq:transverse}
is needed here.

Expanding \eqref{eq:J} and multiplying by $M_U$ gives
\begin{equation}\label{eq:divergence}
	M_UJ_Uh=(P_Uh')'
	+P_U\left(1+\frac{r_0(U)^2}{r_+(U)^2}
	+\frac{r_0(U)^2}{r_-(U)^2}\right)h.
\end{equation}
Indeed, the coefficient of $h''$ is $P_U$, while the coefficient
of $h'$ is
\[
P_U\left(\frac{r_0(U)^2}{r_+(U)^2}\cot t
-\frac{r_0(U)^2}{r_-(U)^2}\tan t\right)=P_U'.
\]
Thus $P_U$ and $M_U$ are scalar weights; in
\eqref{eq:divergence}, $M_UJ_Uh$ means multiplication of $J_Uh$
by $M_U$.

\begin{lemma}\label{lem:endpoints}

The functions $P_U(t)/t$ and $M_U(t)/t$ have smooth positive even
extensions at $t=0$. The functions
$P_U(t)/(\pi/2-t)$ and $M_U(t)/(\pi/2-t)$ have smooth positive
even extensions at $t=\pi/2$.
\end{lemma}

\begin{proof}
Evenness of $U$ at zero gives
$r_0(U)(0)=r_+(U)(0)$, and both radii have even smooth germs.
Consequently,
\[
 \frac{P_U'}{P_U}-\frac1t
\]
has a smooth odd germ at zero. Integrating this identity proves
that $P_U/t$ has a smooth positive even germ. The same follows for
$M_U/t=P_Ur_0(U)^2/t$.

At $t=\pi/2$, one has $r_0(U)=r_-(U)$ at the endpoint and
\[
 \frac{P_U'}{P_U}+\frac1{\pi/2-t}
\]
has a smooth odd germ in the variable $\pi/2-t$. Integration
gives the asserted factorizations there.
\end{proof}

It follows that, for $h,k\in C^2(S^3)^G$, integration by parts
has no endpoint contribution and gives
\begin{align}
 \langle J_Uh,k\rangle_U
 &=-\int_0^{\pi/2}P_Uh'k'\,dt\notag\\
 &\quad+\int_0^{\pi/2}P_U
 \left(1+\frac{r_0(U)^2}{r_+(U)^2}
          +\frac{r_0(U)^2}{r_-(U)^2}\right)hk\,dt
 =\langle h,J_Uk\rangle_U.
 \label{eq:symmetric}
\end{align}
This identity explains the use of $\langle\cdot,\cdot\rangle_U$:
its weight makes the range condition for $J_U$ exactly
orthogonality to $\phi$.

\begin{lemma}\label{lem:simple}
If \eqref{eq:positive} and \eqref{eq:kernel} hold, then
\[
 \ker\bigl(J_U:C^{2,\alpha}(S^3)^G\to C^{0,\alpha}(S^3)^G\bigr)
 =\mathbb R\phi.
\]
\end{lemma}

\begin{proof}
Any kernel element is smooth by elliptic regularity on $S^3$.
If $h$ is such an element, \eqref{eq:divergence} gives
\[
 \bigl[P_U(\phi h'-h\phi')\bigr]'=0
 \qquad(0<t<\pi/2).
\]
The expression tends to zero at $t=0$, since $P_U=O(t)$ and
$h,\phi$ have smooth even endpoint germs. Hence it vanishes
identically. Choose an interior point where $\phi\neq0$.
At that point, the Cauchy data of $h$ are a scalar multiple of
those of $\phi$. Uniqueness for the regular second-order equation
on $(0,\pi/2)$ gives $h\in\mathbb R\phi$.
\end{proof}

\begin{lemma}\label{lem:fredholm}
Under \eqref{eq:positive} and \eqref{eq:kernel},
the map \eqref{eq:range} is a bounded isomorphism.
\end{lemma}

\begin{proof}
The intrinsic operator $J_U$ is a smooth uniformly elliptic
operator on the closed sphere. For a sufficiently large positive
constant $c$, the operator
\[
 c-J_U:C^{2,\alpha}(S^3)\longrightarrow C^{0,\alpha}(S^3)
\]
is an isomorphism, by the maximum principle, Schauder estimates,
and the continuity method. It commutes with the $G$-action;
uniqueness therefore shows that its inverse preserves the
invariant subspaces. Since the inclusion
$C^{2,\alpha}(S^3)^G\hookrightarrow C^{0,\alpha}(S^3)^G$ is compact,
$J_U$ is Fredholm of index zero on these subspaces.

By Lemma~\ref{lem:simple}, its kernel has dimension one. Thus its
range is closed and has codimension one. Equation
\eqref{eq:symmetric}, applied with $k=\phi$, gives
\[
 \operatorname{Ran}J_U
 \subset\{f\in C^{0,\alpha}(S^3)^G:
                 \langle f,\phi\rangle_U=0\}.
\]
The right-hand side also has codimension one, so equality holds.
Every solution can be uniquely adjusted by a multiple of $\phi$
to satisfy $\langle h,\phi\rangle_U=0$. This proves bijectivity
in \eqref{eq:range}; boundedness of the inverse follows from the
bounded inverse theorem.
\end{proof}

\section{Existence of the auxiliary functions}\label{app:existence}

We construct $U$ and $\phi$ together, then give an explicit choice of $\eta$.

\begin{proposition}\label{prop:allhypotheses}
There exist $U,\phi,\eta\in C^\infty(S^3)^G$ satisfying
\eqref{eq:positive}, \eqref{eq:kernel}, and \eqref{eq:transverse}.
The functions $U,\eta$ may be chosen even about $t=\pi/4$, and
$\phi$ odd about that point.
\end{proposition}

\begin{proof}
\emph{Step 1: a strictly convex family.}
Fix $b=\pi/4$ and $T=1/4$. We will choose $0<\epsilon<b/4$
sufficiently small, then keep it fixed as $\tau$ varies. Set
\begin{equation}\label{eq:explicitfamily}
 A(t)=\sqrt{\epsilon^2+\sin^2t},\qquad
 B(t)=\sqrt{\epsilon^2+\cos^2t},\qquad
 U_\tau=1+\tau(A+B),\quad 0\leqslant\tau\leqslant T.
\end{equation}
Each $U_\tau$ is positive, smooth, invariant, and even about $b$;
reflection about $b$ exchanges $A$ and $B$.
Direct differentiation gives
\begin{equation}\label{eq:explicitradii}
\begin{aligned}
 r_0(U_\tau)&=1+\tau\epsilon^2(1+\epsilon^2)(A^{-3}+B^{-3}),\\
 r_+(U_\tau)&=1+\tau\left(\frac{1+\epsilon^2}{A}
                              +\frac{\epsilon^2}{B}\right),\qquad
 r_-(U_\tau)=1+\tau\left(\frac{\epsilon^2}{A}
                              +\frac{1+\epsilon^2}{B}\right).
\end{aligned}
\end{equation}
All three radii are at least $1$, so every $U_\tau$ is strictly convex.

\emph{Step 2: choose the background and its kernel function.}
We will solve the kernel equation for each $\tau$, show that $y_0>0$
on $[0,b]$ while $y_T$ has a zero before $b$, then find a parameter
whose first zero is at $b$.
Write $P_\tau=P_{U_\tau}$ and
$V_\tau=1+r_0(U_\tau)^2/r_+(U_\tau)^2+r_0(U_\tau)^2/r_-(U_\tau)^2$.
By \eqref{eq:divergence}, we solve
\begin{equation}\label{eq:shootingivp}
 (P_\tau y_\tau')'+P_\tau V_\tau y_\tau=0,\qquad
 y_\tau(0)=1,\quad y_\tau'(0)=0.
\end{equation}
Since $P_\tau(0)=0$, we first construct the solution using an integral
equation. Write $P_\tau=t p_\tau$ by Lemma~\ref{lem:endpoints}, and
extend the smooth functions $p_\tau>0$ and $V_\tau$ evenly across zero.
For a regular solution, $P_\tau y_\tau'$ vanishes at zero.
Integrating \eqref{eq:shootingivp} twice gives
\[
 y_\tau(t)=1-\int_0^t\frac1{P_\tau(s)}
                  \int_0^sP_\tau(r)V_\tau(r)y_\tau(r)\,dr\,ds.
\]
The inner integral is $O(s^2)\|y_\tau\|_\infty$; after division by
$P_\tau(s)=s p_\tau(s)$ the integrand is continuous and
$O(|s|)\|y_\tau\|_\infty$. Thus the right-hand side is a contraction
on continuous even functions on $[-\delta,\delta]$ for small $\delta$,
with Lipschitz constant $C\delta^2$. Its fixed point satisfies
\[
 y_\tau'(t)=-\frac{t}{p_\tau(t)}
       \int_0^1s\,p_\tau(ts)V_\tau(ts)y_\tau(ts)\,ds.
\]
This formula gives $y_\tau'(0)=0$ and improves $C^k$ regularity to
$C^{k+1}$, starting from $k=0$; hence the solution is smooth and even.
For fixed $\epsilon$, the contraction is uniform and continuous in
$\tau$; ordinary ODE theory away from zero then gives a unique
extension to $[0,b]$, depending continuously on $\tau$ in $C([0,b])$.

At $\tau=0$, we have $U_0=1$, $V_0=3$, and
$g(t)=\cos(2t)$ satisfies $J_1g=-5g$.
Multiply $(P_0y_0')'=-3P_0y_0$ by $g$ and
$(P_0g')'=-8P_0g$ by $y_0$, and subtract to obtain
\[
 \bigl[P_0(y_0'g-y_0g')\bigr]'=5P_0y_0g.
\]
If $a\leqslant b$ were the first zero of $y_0$, then $y_0>0$ on $[0,a)$
and $y_0'(a)\leqslant0$. Since $g>0$ on $[0,b)$ and $g(b)=0$,
integration from $0$ to $a$ gives
\[
 0\geqslant P_0(a)y_0'(a)g(a)
   =5\int_0^a P_0y_0g\,dt>0.
\]
Here the boundary term at zero vanishes because $P_0(0)=0$.
This contradiction proves $y_0>0$ on $[0,b]$.

At $\tau=T$, write $R_i=r_i(U_T)$, $P=P_T$, $V=V_T$, and $y=y_T$.
In the estimates below, $c,C>0$ are independent of both $t$ and
$\epsilon$ and may change from line to line. For $\epsilon\leqslant t\leqslant b$,
$t/\sqrt2\leqslant\sin t\leqslant t$ gives $t/\sqrt2\leqslant A\leqslant\sqrt2\,t$;
also $1/\sqrt2\leqslant B\leqslant\sqrt5/2$. Hence \eqref{eq:explicitradii} gives
\[
 R_0\leqslant C(1+\epsilon^2/t^3),\qquad
 R_+\geqslant c/t,\qquad c\leqslant R_-\leqslant C.
\]
By the definition \eqref{eq:P} of $P$, using $\cot t\leqslant1/t$ and
$\tan t\leqslant Ct$, we obtain
\[
 |(\log P)'|
 \leqslant R_0^2\left(\frac{\cot t}{R_+^2}
                  +\frac{\tan t}{R_-^2}\right)
 \leqslant Ct(1+\epsilon^2/t^3)^2
 \leqslant C(t+\epsilon^4/t^5).
\]
The integral is bounded independently of $\epsilon$, since
\[
 \int_\epsilon^b(t+\epsilon^4/t^5)\,dt
 =\frac{b^2-\epsilon^2}{2}
   +\frac14\left(1-\frac{\epsilon^4}{b^4}\right)
 \leqslant\frac{b^2}{2}+\frac14.
\]
Together with $P(b)=1$, this bounds $|\log P|$ and hence gives
\begin{equation}\label{eq:shootingweight}
 c\leqslant P(t)\leqslant C\qquad(\epsilon\leqslant t\leqslant b).
\end{equation}
On $[\epsilon,2\epsilon]$, we have $A\leqslant\sqrt5\,\epsilon$, so
$R_0\geqslant T\epsilon^2/A^3\geqslant c/\epsilon$.
Together with $R_-\leqslant C$ and $P\geqslant c$, this gives $PV\geqslant c/\epsilon^2$
there. If $y>0$ on $[0,b)$, then $(Py')'=-PVy<0$ and $Py'(0)=0$,
so $y$ is decreasing. For $2\epsilon\leqslant t<b$, using $P(t)\leqslant C$ gives
\[
 -y'(t)=\frac1{P(t)}\int_0^tPVy\,ds
 \geqslant\frac{y(2\epsilon)}{P(t)}\int_\epsilon^{2\epsilon}PV\,ds
 \geqslant\frac{c_0}{\epsilon}y(2\epsilon),
\]
where $c_0>0$ is independent of $\epsilon$. Integrating from $2\epsilon$
to $b$ yields
\[
 0\leqslant y(b)\leqslant y(2\epsilon)
       \left[1-\frac{c_0(b-2\epsilon)}{\epsilon}\right]<0
\]
for small $\epsilon$, a contradiction since $y(2\epsilon)>0$.
Thus $y_T$ has a zero before $b$. Fix such an $\epsilon$ from now on.

We now stop at the first parameter where positivity is lost:
\begin{equation}\label{eq:firstzero}
 \tau_* \coloneqq \inf\left\{\tau\in[0,T]:
                       \min_{[0,b]}y_\tau\leqslant0\right\}.
\end{equation}
Since $y_0>0$ and $y_T$ has a zero, continuous dependence gives
$0<\tau_*\leqslant T$ and $\min_{[0,b]}y_{\tau_*}=0$.
An interior zero of this nonnegative solution would be a local minimum,
where both its value and derivative vanish. ODE uniqueness would then
force $y_{\tau_*}\equiv0$, contrary to $y_{\tau_*}(0)=1$.
Thus the zero is at $b$, and $y_{\tau_*}>0$ on $[0,b)$.
Take $U=U_{\tau_*}$, reflect $y_{\tau_*}$ oddly across $b$, and
normalize the resulting $\phi$ by $\langle\phi,\phi\rangle_U=1$.
The equation is invariant under reflection, and the reflected solution
has the same value and derivative at $b$. ODE uniqueness therefore
makes the extension smooth there. Its endpoint profiles are smooth
and even, so $J_U\phi=0$ on $S^3$.

\emph{Step 3: choose a transverse direction.}
Write $R_i=r_i(U)$, $q_i=r_i(\phi)$ and $M=M_U$, and denote the
integral in \eqref{eq:transverse} by $\mathcal T(\eta)$.
For $\eta$ supported away from the endpoints, expand $r_i(\eta)$ and
integrate the $\eta''$ term twice and the $\eta'$ terms once.
Since both $\eta$ and $\eta'$ vanish near the endpoints, there are
no boundary terms. This gives $\mathcal T(\eta)=\int_0^{\pi/2}\eta K\,dt$,
where
\begin{equation}\label{eq:middensity}
 K=\left(\frac{M\phi q_0}{R_0^3}\right)''
 -\left[M\phi\left(\frac{\cot t\,q_+}{R_+^3}
                  -\frac{\tan t\,q_-}{R_-^3}\right)\right]'
 +M\phi\sum_i\frac{q_i}{R_i^3}.
\end{equation}
It suffices to show $K(b)>0$: a nonnegative cutoff $\chi$ with
$\chi(b)>0$ will then make $\eta=\chi K$ satisfy $\mathcal T(\eta)>0$.

Put $p=U(b)$, $a=R_0(b)$ and $v=\phi'(b)\neq0$; otherwise
$\phi(b)=\phi'(b)=0$ would imply $\phi\equiv0$ by ODE uniqueness.
Symmetry gives $U'(b)=0$, $U''(b)=a-p$, and
$\phi(b)=\phi''(b)=0$. Since $\cot b=\tan b=1$ and
$r_\pm(h)'(b)=-h'(b)\pm h''(b)$, we obtain
\[
 R_\pm(b)=p,\quad R_\pm'(b)=\pm(a-p),\qquad
 q_0(b)=0,\quad q_\pm(b)=\pm v,\quad q_\pm'(b)=-v.
\]
Also $q_0'(b)=\phi'''(b)+v$. Differentiating the kernel equation
$\sum_i q_i/R_i^2=0$ at $b$ gives
\[
 \frac{q_0'(b)}{a^2}
 =\frac{2v}{p^2}+\frac{4v(a-p)}{p^3}
 =\frac{2v(2a-p)}{p^3}.
\]
Because $\phi(b)=q_0(b)=0$, only the product-rule term
$2\phi'(b)q_0'(b)$ contributes to the first term of $K(b)$.
In the second term, only the derivative of $\phi$ contributes, and
the parentheses have value $2v/p^3$; the last term vanishes. Thus
\begin{equation}\label{eq:midpositive}
 K(b)=\frac{2M(b)vq_0'(b)}{a^3}
       -\frac{2M(b)v^2}{p^3}
     =\frac{2M(b)v^2(3a-2p)}{ap^3}>0.
\end{equation}
Indeed, \eqref{eq:explicitfamily}--\eqref{eq:explicitradii} give
$a\geqslant1$ and $p=1+\tau_*\sqrt{2+4\epsilon^2}<1+2T=3/2$,
since $\tau_*\leqslant T=1/4$ and $\epsilon<1/2$. Hence $3a-2p>0$.

For an explicit cutoff, set
\[
 \rho(s)=\begin{cases}
 e^{-1/(1-s^2)},&|s|<1,\\
 0,&|s|\geqslant1,
 \end{cases}
 \qquad \chi(t)=\rho\!\left(\frac{2(t-b)}b\right),
\]
and define
\begin{equation}\label{eq:directeta}
 \eta(t)=\chi(t)K(t).
\end{equation}
Since $\chi$ vanishes outside $[b/2,3b/2]$, $\eta$ extends smoothly
to $S^3$. Since $M$ is even about $b$, the expressions inside the
double and single derivatives in \eqref{eq:middensity} are even and
odd, respectively; the last term is even. Hence $K$ and $\eta$ are even.
Finally,
\begin{equation}\label{eq:verifiedtransverse}
 \mathcal T(\eta)=\int_0^{\pi/2}\chi K^2\,dt>0,
\end{equation}
because $\chi\geqslant0$ everywhere and, by continuity, $\chi K^2>0$
near $b$. This proves \eqref{eq:transverse}.
\end{proof}

\end{document}